\documentclass[reqno]{amsart}

\usepackage{amssymb}
\usepackage{mathtools}
\usepackage{a4wide,amsmath}
\usepackage{mathrsfs}
\usepackage{amsthm}
\numberwithin{equation}{section}
\numberwithin{figure}{section}
\numberwithin{table}{section}
\usepackage{subfig}
\usepackage[section]{placeins}
\usepackage{graphicx}
\usepackage{ifpdf}
\ifpdf
\DeclareGraphicsExtensions{.pdf,.eps,.jpg,.png}	
\usepackage[suffix=]{epstopdf}
\fi
\usepackage{xcolor}
\usepackage[utf8]{inputenc}
\usepackage{hyperref}
\hypersetup{hidelinks}

\mathtoolsset{showonlyrefs}

\theoremstyle{plain}
\newtheorem{theorem}{Theorem}[section]

\newtheorem{proposition}[theorem]{Proposition}

\theoremstyle{definition}

\theoremstyle{remark}
\newtheorem{remark}[theorem]{Remark}
\newcommand{\norm}[1]{\lVert#1\rVert}
\newcommand{\abs}[1]{\lvert#1\rvert} 
\newcommand{\inner}[1]{\langle#1\rangle} 
\newcommand{\e}{\mathrm{e}}
\newcommand{\I}{\mathrm{I}}
\newcommand{\di}{\mathrm{d}}
\newcommand{\R}{\mathbb{R}}
\newcommand{\C}{\mathbb{C}}
\newcommand{\N}{\mathbb{N}}
\newcommand{\Z}{\mathbb{Z}}

\begin{document}

\title[An adaptive direct reconstruction method]{An adaptive direct reconstruction method for a linearized problem of electrical impedance tomography}

\author[M.~Hirvensalo]{Markus Hirvensalo}
\address[M.~Hirvensalo]{School of Engineering Sciences, LUT University, Lappeenranta, Finland.}
\email{Markus.Hirvensalo@lut.fi}

\begin{abstract}
    We present a direct reconstruction method for the three-dimensional linearized problem of electrical impedance tomography on an arbitrary bounded Lipschitz domain.
    The method extends the algorithm of Garde and Hirvensalo [SIAM J.\ Appl.\ Math., 85(1), (2025), pp. 210--223], which reconstructs the perturbation in the unit ball in a Zernike basis by forward substitution using spherical harmonic boundary currents.
    We show that the ball enters that algorithm only as a bound for the support of the perturbation.
    On any domain with a known boundary, the perturbation can be reconstructed in a Zernike basis on a {\em reconstruction ball} that contains its support, with the same formula and the same precomputed constants, once the boundary currents are adapted to the geometry; this ball need not contain the domain.
    A ball enclosing the domain requires no prior information, whereas a smaller ball around an approximately known support concentrates the whole basis on the region of interest.
    We combine the two into an adaptive two-stage method, which in a numerical example on a non-convex domain requires only nine applied current patterns, each with voltage data on the whole boundary.
    The errors from measurement noise and from violations of the support condition are expressed exactly in the data, which shows how the choice of the ball affects the data errors.
    Neither forward solves nor computationally heavy calculations are needed in the reconstruction.
\end{abstract}	

\maketitle

\section{Introduction} \label{sec:intro}

Electrical impedance tomography (EIT) aims to recover internal conductivity changes from currents and voltages measured on the boundary of an object~\cite{Adler2021, Mueller2012}, with applications ranging from health care~\cite{Frerichs2017} to industrial processes~\cite{York2001}.
In real applications, the object is rarely spherical, and an inaccurate boundary model distorts reconstructions~\cite{Nissinen2011}. Moreover, the conductivity change of interest may be known to occupy only a small part of the domain.
A direct method should therefore accommodate the measurement geometry and still concentrate resolution on a localized region.
Iterative methods address this through regularized optimization~\cite{Lechleiter2008, Vauhkonen1998}.
Direct methods, such as the D-bar method~\cite{Hamilton2021}, Calder\'on's method~\cite{Boverman2009, Calderon1980}, the factorization method~\cite{Bruhl2000} and monotonicity-based methods~\cite{Harrach2013, Tamburrino2002}, avoid iterations but typically use a full set of current patterns, so the information supplied by an individual pattern, see e.g.~\cite{Dobson1994, Isaacson1986}, remains implicit.

This paper develops a direct method in which this information is explicit, for the three-dimensional linearized problem around a homogeneous background~\cite{Calderon1980}.
We show that the Zernike reconstruction formula of~\cite{Garde2025} applies on any known bounded Lipschitz domain once the boundary currents are adapted to its geometry, and that the reconstruction ball need only contain the conductivity perturbation.
An enclosing ball then requires no support information, while a smaller ball concentrates the reconstruction on a localized region; this supports a coarse-to-local strategy, and explicit data-error formulas describe the effects of the choice of the ball, measurement noise, and perturbations lying outside the chosen ball.

\subsection{Article structure and notation}

Section~\ref{sec:setting} introduces the linearized problem and the embedded current patterns, and states the main result, Theorem~\ref{thm:main}; Section~\ref{sec:earlier} relates it to earlier work.
Section~\ref{sec:tools} defines the data for square-integrable perturbations, and in Section~\ref{sec:stability}, Proposition~\ref{prop:data} expresses the errors from noise and from a violated support condition exactly in the data.
Section~\ref{sec:numerics} demonstrates an adaptive two-stage reconstruction on a non-convex domain, Section~\ref{sec:conclusions} concludes, and the proofs are given in Appendix~\ref{sec:proofs}.

A \emph{bounded Lipschitz domain} is a bounded, open and connected set whose boundary is locally the graph of a Lipschitz function.
Its exterior unit normal \( \nu \) exists almost everywhere and we write \( \partial_\nu u := \nu \cdot \nabla u \).
We denote by \( \abs{ \,\cdot \,} \) the Euclidean norm in \( \R^3 \) and \( \C^3 \).
We use spherical coordinates \( (r, \theta, \varphi) \) and denote by \( \nabla_{\partial B} \) the surface gradient on the unit sphere.
For a Hilbert space \( X \), \( \mathscr{L}(X) \) denotes the space of bounded linear operators on \( X \).
We define \( \N := \{1, 2, \dots\} \), \( \N_0 := \N \cup \{0\} \), and \( \Z_\ell := \{-\ell, \dots, \ell\} \) for \( \ell \in \N_0 \).

\section{Problem setting and the main result} \label{sec:setting}

Let \( \Omega \subset \R^3 \) be a bounded Lipschitz domain with exterior unit normal \( \nu \), and let \( \gamma \in L^\infty(\Omega) \) be a real-valued conductivity bounded from below by a positive constant.
Input currents are described by surface current densities \( f \) in the space
\begin{equation}
    L^2_\diamond(\partial \Omega) := \{ g\in L^2(\partial \Omega) \mid \inner{g,1}_{L^2(\partial \Omega)} = 0 \}.
\end{equation}
A current density \( f \in L^2_\diamond(\partial \Omega) \) induces the electric potential \( u \) that satisfies the conductivity equation:
\begin{equation} \label{eq:strong_form}
    -{\rm div}(\gamma\nabla u) = 0 \text{ in } \Omega, \qquad \nu \cdot (\gamma \nabla u) = f \text{ on } \partial \Omega.
\end{equation}
By the Lax--Milgram lemma, \eqref{eq:strong_form} has a unique weak solution \( u^\gamma_f \) in the space
\begin{equation}
    H_\diamond^1(\Omega) := \{w\in H^1(\Omega) \mid w|_{\partial \Omega} \in L^2_\diamond(\partial \Omega)\},
\end{equation}
where the zero mean of the trace fixes the ground level of the potential.
The Neumann-to-Dirichlet (ND) operator
\begin{equation} \label{eq:ND_map}
    \Lambda_\Omega(\gamma) f = u^\gamma_f |_{\partial \Omega},
\end{equation}
maps an admissible input current to the corresponding potential observed on the boundary \( \partial \Omega \).
The ND operator defined by \eqref{eq:ND_map} is a compact and self-adjoint operator on \( L^2_\diamond(\partial \Omega) \).
The mathematical model of EIT is the \emph{Calder\'on problem}, which is to reconstruct \( \gamma \) from \( \Lambda_\Omega(\gamma) \). 
For the uniqueness and stability theory of the Calder\'on problem, see e.g.~\cite{Uhlmann2009}.

The definition \eqref{eq:ND_map} extends to complex-valued conductivities whose real part is bounded from below by a positive constant, and it is well known that the mapping \( \gamma \mapsto \Lambda_\Omega(\gamma) \) is Fr\'echet differentiable with respect to complex-valued perturbations \( \eta \in L^\infty(\Omega) \).
Its derivative at \( \gamma = 1 \) in the direction \( \eta \), denoted \( F_\Omega \eta \), is characterized by
\begin{equation} \label{eq:frechet_redef}
    \inner{(F_\Omega \eta) f, g}_{L^2(\partial \Omega)} = -\int_\Omega \eta \nabla u_f \cdot \overline{\nabla u_g} \,\di x, \quad f, g \in L^2_\diamond(\partial \Omega),
\end{equation}
where \( u_f \) and \( u_g \) are the harmonic functions in \( \Omega \) with Neumann traces \( f \) and \( g \), respectively.
The linearized problem of EIT, which we consider in this work, is to reconstruct \( \eta \) from \( F_\Omega \eta \).
We also consider perturbations \( \eta \in L^2(\Omega) \): for the current patterns used in this work, the right-hand side of \eqref{eq:frechet_redef} still converges, and we use it to define the data, see \eqref{eq:data_L2} in Section~\ref{sec:data_L2}.

\subsection{Main result} \label{sec:main}

Let \( B \) be the open unit ball and let \( Y^m_\ell \) be the \( L^2(\partial B) \)-orthonormal spherical harmonics, given explicitly by
\begin{equation} \label{eq:sphe_harm}
    Y_\ell^m(\theta,\varphi) = \sqrt{\frac{2\ell+1}{4\pi}\frac{(\ell-m)!}{(\ell+m)!}} \, P^m_\ell(\cos\theta) \, \e^{\I m\varphi}, \quad \ell \in \N_0, \enskip m \in \Z_\ell,
\end{equation}
where \( P^m_\ell \) denotes the associated Legendre polynomial with the Condon--Shortley phase.
The zonal harmonics \( p_\ell := Y^0_\ell \), for \( \ell \in \N \), are of special interest, since they serve as the input boundary currents.
As physical currents they are simple, since they are real-valued and depend only on the polar angle.

Each spherical harmonic extends to a polynomial in the whole space.
The \emph{solid harmonic}
\begin{equation} \label{eq:solid}
    h^m_\ell(y) := \abs{y}^\ell \, Y^m_\ell\Bigl(\frac{y}{\abs{y}}\Bigr)
\end{equation}
is a homogeneous harmonic polynomial of degree \( \ell \) on \( \R^3 \) that coincides with \( Y^m_\ell \) on the unit sphere \cite[Chapter~5]{Axler_2001}.
Its radial derivative on the unit sphere is \( \ell \, Y^m_\ell \), so for \( \ell \in \N \) the scaled polynomial \( u^m_\ell := \ell^{-1} h^m_\ell \) is the solution of \eqref{eq:strong_form} in the unit ball with \( \gamma = 1 \) and \( Y^m_\ell \) as the Neumann boundary value.

The perturbation \( \eta \) is represented in the three-dimensional Zernike basis.
The polynomials
\begin{equation}
    \psi^{k,m}_\ell := R^k_\ell(r) Y^m_\ell(\theta, \varphi), \qquad k, \ell \in \N_0, \enskip m \in \Z_\ell,
\end{equation}
form an orthonormal basis of \( L^2(B) \), where the radial Zernike polynomials are
\begin{equation} \label{eq:radial_pols}
    R_\ell^k(r) = \sqrt{2 \ell + 4 k + 3}\sum^k_{s = 0} (-1)^s\binom{k}{s}\binom{\ell+2k-s+\tfrac{1}{2}}{k} r^{\ell+2k-2s}.
\end{equation}
In the above, the binomial coefficient is generalized to non-integer arguments through the Gamma function.
For additional details on Zernike polynomials, see e.g.~\cite{Garde2026}.
As we shall see, the index \( k \) is tied to the measurements: the coefficients with a given \( k \) are obtained once the measurement with the boundary current \( p_{k+1} \) is added to the previous ones.

The new ingredient is a {\em reconstruction ball} \( B_\rho(x_c) \) with center \( x_c \in \R^3 \) and radius \( \rho > 0 \).
The reconstruction ball is related to the unit ball by the affine map
\begin{equation} \label{eq:T}
    T y := \rho y + x_c,
\end{equation}
which maps \( B \) onto \( B_\rho(x_c) \).
The unit ball potentials \( u^m_\ell \) are mapped to \( B_\rho(x_c) \) by
\begin{equation} \label{eq:u_hat}
    \hat{u}^m_\ell = \rho \, u^m_\ell \circ T^{-1}.
\end{equation}
In the above, the scaling by the radius \( \rho \) appears since the normal derivative of \( \hat{u}^m_\ell \) through the sphere \( \partial B_\rho(x_c) \) is exactly \( Y^m_\ell \circ T^{-1} \).
For \( \ell \in \N \), the \emph{embedded current patterns} are the currents of these potentials through \( \partial \Omega \),
\begin{equation} \label{eq:Y_hat}
    \hat{Y}^m_\ell := \partial_\nu \hat{u}^m_\ell \big|_{\partial \Omega}, \qquad \hat{p}_\ell := \hat{Y}^0_\ell.
\end{equation}
If \( \Omega \subset B_\rho(x_c) \), then physically \( \hat{Y}^m_\ell \) is the current that would flow through \( \partial \Omega \) if \( \Omega \) were cut out of the homogeneous ball \( B_\rho(x_c) \) driven by the current density \( Y^m_\ell \circ T^{-1} \) on its surface.
In general, \( \hat{u}^m_\ell \) is the harmonic polynomial that continues the potential of this driven ball to all of \( \R^3 \).
The embedded current patterns depend on \( \Omega \), \( x_c \) and \( \rho \), which we suppress from the notation.
These currents can be written explicitly, see \eqref{eq:hat_Y_explicit} below.

Finally, we transport the perturbation to the unit ball.
Let \( \eta_0 \) be the extension of \( \eta \) by zero to \( \R^3 \), and let
\begin{equation} \label{eq:eta_expand}
    \eta_T := (\eta_0 \circ T)|_B = \sum^\infty_{k=0}\sum^\infty_{\ell=0}\sum^\ell_{m=-\ell} c_\ell^{k,m}\psi_\ell^{k,m} \in L^2(B).
\end{equation}
In other words, \( \eta_T \) is what one sees of \( \eta \) through the reconstruction ball \( B_\rho(x_c) \), rescaled to the unit ball.
\begin{theorem} \label{thm:main}
    Let \( \Omega \subset \R^3 \) be a bounded Lipschitz domain and \( \eta \in L^2(\Omega) \).
    Let \( B_\rho(x_c) \) be a ball such that \( \eta = 0 \) almost everywhere in \( \Omega \setminus B_\rho(x_c) \).
    Then the Zernike coefficients of \( \eta_T \) in \eqref{eq:eta_expand} are given by
    \begin{equation} \label{eq:algo}
        c^{k,m}_\ell = \big( Q_{\ell,0}^{k,m,k} \big)^{-1} \Bigl( d^{k,m}_\ell - \sum_{q=0}^{k-1}\sum_{s = 0}^{k-q} Q_{\ell,s}^{k,m,q}c_{\ell+2s}^{q,m} \Bigr), \quad k, \ell \in \N_0, \enskip m \in \Z_\ell.
    \end{equation}
    The data are measurements on \( \partial \Omega \) with the embedded current patterns \eqref{eq:Y_hat}, understood in the sense of \eqref{eq:data_L2},
    \begin{equation} \label{eq:data}
        d^{k,m}_\ell := \rho^{-3} \inner{(F_\Omega \eta) \, \hat{p}_{k+1}, \hat{Y}^m_{\ell+k+1}}_{L^2(\partial \Omega)},
    \end{equation}
    and the universal constants are
    \begin{equation} \label{eq:Q}
        Q_{\ell,s}^{k,m,q} = (-1)^{m+1}\frac{\sqrt{2\ell+4q+4s+3}(k-s+1)(k-q-s+1)_q}{(k+1)(\ell+k+1)(\ell+k+s+\tfrac{5}{2})_q}\int_{\partial B} Y_{k+1}^0 Y_{\ell+k+1}^{-m}Y_{\ell+2s}^{m}\,\di S,
    \end{equation}
    with the Pochhammer symbol \( (x)_q = \Gamma(x+q)/\Gamma(x) \).
    Moreover,
    \begin{equation} \label{eq:eta_representation}
        \eta_0 = \sum^\infty_{k=0}\sum^\infty_{\ell=0}\sum^\ell_{m=-\ell} c_\ell^{k,m} \, \psi_\ell^{k,m} \circ T^{-1} \quad \text{in } L^2(B_\rho(x_c)),
    \end{equation}
    so that the series represents \( \eta \) on \( \Omega \cap B_\rho(x_c) \) and vanishes on \( B_\rho(x_c) \setminus \Omega \).
\end{theorem}
\begin{proof}
    The proof is given in Appendix~\ref{sec:proof}.
\end{proof}

We refer to the assumption \( \eta = 0 \) almost everywhere in \( \Omega \setminus B_\rho(x_c) \) as the {\em support condition}; it holds for every \( \eta \) if \( \Omega \subset B_\rho(x_c) \).
The constants \eqref{eq:Q} are the same as in the unit ball; they depend neither on the perturbation nor on the domain or the reconstruction ball, so they can be precomputed.
Equivalently, the data and the coefficients satisfy the lower triangular system
\begin{equation} \label{eq:forward}
    d^{k,m}_\ell = \sum_{q=0}^{k} \sum_{s=0}^{k-q} Q^{k,m,q}_{\ell,s} \, c^{q,m}_{\ell+2s}, \qquad k, \ell \in \N_0, \enskip m \in \Z_\ell,
\end{equation}
whose diagonal entries \( Q^{k,m,k}_{\ell,0} \) are nonzero~\cite{Garde2025}, and \eqref{eq:algo} is its solution by forward substitution.
For \( \Omega = B \), \( x_c = 0 \) and \( \rho = 1 \), the embedded current patterns are the spherical harmonics themselves, and Theorem~\ref{thm:main} reduces to the main result of \cite{Garde2025}, here extended from \( L^3(B) \) to \( L^2(B) \).

Theorem~\ref{thm:main} places no condition on how \( \Omega \) and \( B_\rho(x_c) \) are positioned relative to each other; only the support condition is required.
Two choices of reconstruction balls are of particular interest.
The first is a ball that encloses the whole domain, which we call the {\em enclosing ball}.
Then no prior information is needed.
A natural choice for the enclosing ball is the smallest ball containing \( \Omega \).
This is the most direct generalization of the unit ball method in \cite{Garde2025} to other geometries.
The second ball of interest is a smaller ball concentrated near the perturbation, which we call the {\em zoom ball}.
The Zernike basis then lives entirely in the region of interest, and a truncated expansion resolves \( \eta \) at a finer scale than the same truncation in an enclosing ball.
The zoom ball may lie inside \( \Omega \), but it may also extend beyond \( \partial \Omega \).

The choice between the two balls affects the stability of the reconstruction, and the effect of violating the support condition is studied in Section~\ref{sec:stability}.
In Section~\ref{sec:numerics} we combine the two choices of reconstruction balls and solve the inverse problem in two stages.
A reconstruction in the enclosing ball from a few measurements locates the perturbation, and a second set of measurements with new embedded current patterns of a zoom ball then refines it.
Since the zoom ball is in general not concentric with the enclosing ball, the second stage requires new measurements, and the experiment becomes adaptive.
\begin{remark} \label{remark:concentric}
    For a fixed center, the embedded current patterns depend on the radius of the ball only through a scalar factor.
    Let \( \rho' > 0 \), and denote by \( T' y := \rho' y + x_c \) the affine map of the concentric ball \( B_{\rho'}(x_c) \), so that \( T'^{-1} x = (\rho / \rho') \, T^{-1} x \).
    Since \( \nabla u^m_n \) is homogeneous of degree \( n - 1 \), \eqref{eq:grad_u_hat} shows that the embedded current patterns of degree \( n \) of the ball \( B_{\rho'}(x_c) \) are those of \( B_\rho(x_c) \) multiplied by \( (\rho / \rho')^{n-1} \).
    The measured voltages are scaled in the same way, and the data \eqref{eq:data} of \( B_{\rho'}(x_c) \) are those of \( B_\rho(x_c) \) multiplied by \( (\rho / \rho')^{\ell+2k+3} \).
    Hence the data of a smaller (or larger) concentric ball are obtained without new measurements, and Theorem~\ref{thm:main} applies to them whenever that ball still satisfies the support condition.
    New measurements are needed only when the center of the reconstruction ball is moved.
\end{remark}

\section{Relation to earlier work} \label{sec:earlier}

The linearized problem is uniquely solvable: Calder\'on's original argument shows that if \( F_\Omega \eta = 0 \), then the Fourier transform of the zero extension of \( \eta \) vanishes \cite{Calderon1980}.
For the linearized problem itself, the standard approach in a general domain is a one-step reconstruction that minimizes a regularized least-squares misfit~\cite{Adler2021, Mueller2012}.
All measurements are then used at once, the resolution is governed by the regularization, and the contribution of an individual measurement remains implicit.

The method of Theorem~\ref{thm:main} is instead recursive.
The applied currents form a single family \( \hat{p}_1, \hat{p}_2, \dots \), and the measurement with \( \hat{p}_{K+1} \) adds precisely the coefficients with radial index \( k = K \), without changing those computed before.
The recursion can therefore be stopped at any depth \( K \).
The \( K+1 \) measurements made so far determine exactly the coefficients of the truncated expansion
\begin{equation} \label{eq:eta_K}
    \eta_{K} = \sum^K_{k=0} \sum_{\ell=0}^\infty \sum^\ell_{m = -\ell} c^{k, m}_\ell \psi^{k,m}_\ell,
\end{equation}
so that each single measurement recovers an infinite-dimensional part of \( \eta_T \).
One knows exactly what each measurement contributes, the inversion requires no forward solves, and the perturbation may even be unbounded.

The formula \eqref{eq:algo} was derived in \cite{Garde2025} for \( \Omega = B \); a two-dimensional counterpart, for bounded simply connected \( C^{1,\alpha} \) domains, is given in \cite{Garde2024a} and studied numerically in \cite{Autio2025}.
Zernike polynomials and a lower triangular system solved by forward substitution were already used in~\cite{Allers1991} to analyze the stability and resolution of the linearized problem in the unit disc.
The derivation in \cite{Garde2025} used the geometry of the ball in an essential way, since the Zernike polynomials are tailored to the ball and the spherical harmonics to the sphere.
One might expect that a general domain requires a new basis and new constants.
We show that this is not the case: the geometry of \( \Omega \) enters only through the embedded current patterns, and the ball enters only as a bound for the support of \( \eta \).
This is particularly interesting since, unlike in two dimensions, the Riemann mapping theorem has no counterpart in three or more dimensions, so results for the ball cannot be transferred to general domains by a conformal change of variables~\cite{Iwaniec2001}.

The idea of using harmonic functions defined on all of \( \R^3 \) as boundary data goes back to Calder\'on \cite{Calderon1980}, and Calder\'on's method has been implemented as a direct reconstruction algorithm also on general domains, see e.g.~\cite{Boverman2009, Muller2017, Shin2020}.
In contrast to these Fourier-based methods, which use a full set of current patterns, the present method requires a single applied current per level: the \( K+1 \) currents \( \hat{p}_1, \dots, \hat{p}_{K+1} \) determine all coefficients of \( \eta_K \) in \eqref{eq:eta_K} exactly, through a finite triangular recursion with precomputable constants.
Moreover, the whole basis can be localized to any ball containing the support of the perturbation, with the effect of this choice expressed exactly in the data by Proposition~\ref{prop:data}, and since the currents depend on the ball, the experiment can be made adaptive.

\section{Embedded current patterns and linearized data} \label{sec:tools}

\subsection{Embedded current patterns} \label{sec:embedded}

Let \( \ell \in \N \) and \( m \in \Z_\ell \).
The key property of \( u^m_\ell \) that we need is that it is a harmonic polynomial on all of \( \R^3 \) \cite[Chapter~5]{Axler_2001}.
A translation and a dilation preserve this property, so \( \hat{u}^m_\ell \) in \eqref{eq:u_hat} is also a harmonic polynomial on \( \R^3 \).
By the chain rule, the factor \( \rho \) in \eqref{eq:u_hat} cancels against the derivative of \( T^{-1} \), and
\begin{equation} \label{eq:grad_u_hat}
    \nabla \hat{u}^m_\ell = (\nabla u^m_\ell) \circ T^{-1}.
\end{equation}
Thus the current field of the embedded pattern is the current field of the unit ball, moved to \( B_\rho(x_c) \).
In particular \( \hat{u}^m_\ell \) is smooth up to the boundary of \( \Omega \), whatever the position of \( \Omega \) relative to the ball, and \( \hat{Y}^m_\ell \) is bounded on \( \partial \Omega \).

Two classical identities show that \( \hat{Y}^m_\ell \) is an admissible current pattern with potential \( \hat{u}^m_\ell \).
Both are valid on Lipschitz domains for functions that are smooth up to the boundary, see \cite[Theorem~3.34]{McLean2000} for the divergence theorem and \cite[Theorem~4.4]{McLean2000} for Green's first identity.
The divergence theorem with \eqref{eq:Y_hat} gives
\begin{equation} \label{eq:hat_Y_mean}
    \int_{\partial \Omega} \hat{Y}^m_\ell \, \di S = \int_{\partial \Omega} \partial_\nu \hat{u}^m_\ell \, \di S =  \int_\Omega \Delta \hat{u}^m_\ell \, \di x = 0,
\end{equation}
so the embedded current pattern has zero mean. Similarly, Green's first identity gives
\begin{equation} \label{eq:hat_Y_weak}
    \int_\Omega \nabla \hat{u}^m_\ell \cdot \overline{\nabla w} \, \di x = \int_{\partial \Omega} \hat{Y}^m_\ell \, \overline{w} \, \di S, \qquad w \in H^1(\Omega),
\end{equation}
which is the weak form of \eqref{eq:strong_form} with \( \gamma = 1 \) and \( f = \hat{Y}^m_\ell \).
Hence the potential driven by \( \hat{Y}^m_\ell \) in the homogeneous domain \( \Omega \) is \( \hat{u}^m_\ell \), up to an additive constant, which does not affect the gradients of the potentials.

For numerical purposes, the embedded current patterns can be written explicitly.
Denote \( \xi := y / \abs{y} \) for \( y \neq 0 \).
Splitting the gradient of the solid harmonic into its radial and tangential parts gives
\begin{equation}
    \nabla h^m_\ell(y) = \abs{y}^{\ell-1} \Bigl( \ell \, Y^m_\ell(\xi) \, \xi + \nabla_{\partial B} Y^m_\ell(\xi) \Bigr),
\end{equation}
and by \eqref{eq:grad_u_hat}, for almost every \( x \in \partial \Omega \setminus \{x_c\} \) and \( y = T^{-1}x = (x - x_c)/\rho \),
\begin{equation} \label{eq:hat_Y_explicit}
    \hat{Y}^m_\ell(x) = \abs{y}^{\ell-1} \, \nu(x) \cdot \Big( Y^m_\ell(\xi) \, \xi + \frac{1}{\ell} \nabla_{\partial B} Y^m_\ell(\xi) \Big).
\end{equation}
The first term is the radial part of the current, which alone is present on the sphere \( \partial B_\rho(x_c) \).
The second term is the tangential part, which appears because \( \partial \Omega \) is in general not perpendicular to the radial direction.

\subsection{Linearized data for square-integrable perturbations} \label{sec:data_L2}

By \eqref{eq:hat_Y_weak}, the potentials driven by two embedded current patterns are the harmonic polynomials \eqref{eq:u_hat}.
The product of the gradients in \eqref{eq:frechet_redef} is then a polynomial as well, and it is bounded on the bounded set \( \Omega \).
The integral therefore converges for every \( \eta \in L^2(\Omega) \), and for \( \ell_1, \ell_2 \in \N \), \( m_1 \in \Z_{\ell_1} \) and \( m_2 \in \Z_{\ell_2} \) we set
\begin{equation} \label{eq:data_L2}
    \inner{(F_\Omega \eta) \hat{Y}^{m_1}_{\ell_1}, \hat{Y}^{m_2}_{\ell_2}}_{L^2(\partial \Omega)} := -\int_\Omega \eta \, \nabla \hat{u}^{m_1}_{\ell_1} \cdot \overline{\nabla \hat{u}^{m_2}_{\ell_2}} \, \di x, \qquad \eta \in L^2(\Omega).
\end{equation}
For bounded perturbations this coincides with \eqref{eq:frechet_redef}.
Since the right-hand side of \eqref{eq:data_L2} is continuous in \( \eta \) with respect to the \( L^2(\Omega) \)-norm, and \( L^\infty(\Omega) \) is dense in \( L^2(\Omega) \), the definition \eqref{eq:data_L2} is the unique continuous extension of these data from bounded to square-integrable perturbations.
This is consistent with \cite[Remark~4.1]{Garde2025}, where the data are defined through an extension of \( F \) to \( L^3 \)~\cite[Appendix~A]{Garde2025}; that extension is not needed here.

\section{On stability and the choice of the reconstruction ball} \label{sec:stability}

Theorem~\ref{thm:main} is exact, but in practice the data contain errors, and the support condition may hold only approximately.
We now drop the support condition and let \( B_\rho(x_c) \) be any ball, so that \( \eta_T \) defined as in \eqref{eq:eta_expand} may capture only part of \( \eta \).
Then at best one can hope to recover the Zernike coefficients \( c^{k,m}_\ell \) of \( \eta_T \).
In order to reconstruct \( \eta_T \) with Theorem~\ref{thm:main}, we would need the data of the cut-off perturbation \( \eta \chi_{B_\rho(x_c)} \), which satisfies the support condition. 
The formula \eqref{eq:algo} would then return these coefficients from the data
\begin{equation} \label{eq:data_in}
    d^{k,m}_\ell = \rho^{-3} \inner{\big( F_\Omega (\eta \chi_{B_\rho(x_c)}) \big) \, \hat{p}_{k+1}, \hat{Y}^m_{\ell+k+1}}_{L^2(\partial \Omega)}.
\end{equation}
Here \( \chi_{B_\rho(x_c)} \) is the characteristic function of the reconstruction ball. 
In this section, \( d^{k,m}_\ell \) refers to \eqref{eq:data_in}, which coincides with \eqref{eq:data} whenever the support condition holds.

The data available in practice differ from \eqref{eq:data_in} in two ways.
First, the currents are those of the reconstruction ball, but the measurement is affected by all of \( \eta \), including any part outside the ball.
Second, the measurements contain errors, which we model by a bounded linear operator \( E \) on \( L^2_\diamond(\partial \Omega) \) with \( \norm{E}_{\mathscr{L}(L^2_\diamond(\partial \Omega))} \leq \varepsilon \).
For a bounded perturbation, \( E \) may also include the linearization error \( \Lambda_\Omega(1 + \eta) - \Lambda_\Omega(1) - F_\Omega \eta \), whose norm is of second order in \( \norm{\eta}_{L^\infty(\Omega)} \), see e.g.~\cite{Garde2022}.
The measured data are
\begin{equation} \label{eq:data_noisy}
    \tilde{d}^{k,m}_\ell := \rho^{-3} \inner{(F_\Omega \eta) \, \hat{p}_{k+1}, \hat{Y}^m_{\ell+k+1}}_{L^2(\partial \Omega)} + \rho^{-3} \inner{E \, \hat{p}_{k+1}, \hat{Y}^m_{\ell+k+1}}_{L^2(\partial \Omega)},
\end{equation}
where the first term is defined by \eqref{eq:data_L2}, and the second is well defined since the embedded current patterns belong to \( L^2_\diamond(\partial \Omega) \) by \eqref{eq:hat_Y_mean}.
We denote by \( \tilde{c}^{k,m}_\ell \) the coefficients returned by \eqref{eq:algo} from these values.
The reconstruction formula \eqref{eq:algo} thus expects the values \eqref{eq:data_in}, but it is given the values \eqref{eq:data_noisy}.

The size of the errors depends on the geometry through the embedded current patterns.
By \eqref{eq:hat_Y_explicit}, the embedded current patterns of degree \( n \) are scaled at \( x \in \partial \Omega \) by the factor \( \abs{T^{-1} x}^{n-1} \), where \( \abs{T^{-1} x} = \abs{x - x_c} / \rho \) is the distance from the center of the ball relative to its radius.
We measure this with the weights
\begin{equation} \label{eq:M}
    M_n := \Bigl( \int_{\partial \Omega} \abs{T^{-1} x}^{2n-2} \, \di S \Bigr)^{1/2}, \qquad n \in \N.
\end{equation}
The embedded current patterns are small where \( \partial \Omega \) lies inside the ball and large where it lies outside, the more so the higher the degree of the pattern.
We define the largest distance from \( x_c \) to \( \partial \Omega \), relative to \( \rho \), by
\begin{equation} \label{eq:kappa}
    \kappa := \max_{x \in \partial \Omega} \abs{T^{-1} x},
\end{equation}
which then bounds the weights, \( M_n \leq \abs{\partial \Omega}^{1/2} \kappa^{n-1} \), where \( \abs{\partial \Omega} \) is the surface measure of \( \partial \Omega \).

The gradients of the unit ball potentials satisfy
\begin{equation} \label{eq:C_n}
    \abs{\nabla u^m_n(y)} \leq C_n \abs{y}^{n-1}, \qquad C_n := \max_{m \in \Z_n} \max_{\abs{\xi} = 1} \abs{\nabla u^m_n(\xi)},
\end{equation}
for \( y \in \R^3 \) with the convention \( \abs{y}^0 = 1 \).
Indeed, the components of \( \nabla u^m_n \) are homogeneous polynomials of degree \( n - 1 \), so that \( \abs{\nabla u^m_n(y)} = \abs{y}^{n-1} \abs{\nabla u^m_n(y / \abs{y})} \) for \( y \neq 0 \), and the constant \( C_n \) is finite by the continuity of \( \nabla u^m_n \) on the unit sphere.
For \( y = 0 \), the gradient vanishes if \( n \geq 2 \) and is constant if \( n = 1 \).

The difference between the measured data \eqref{eq:data_noisy} and the expected data \eqref{eq:data_in} consists of two terms.
The first is the noise term, which is defined by
\begin{equation} \label{eq:e_noise}
    e^{k,m}_{\ell,{\rm noise}} := \rho^{-3} \inner{E \, \hat{p}_{k+1}, \hat{Y}^m_{\ell+k+1}}_{L^2(\partial \Omega)},
\end{equation}
and the second is the contribution of \( \eta \) outside the reconstruction ball, defined explicitly by the integral
\begin{equation} \label{eq:e_out}
        e^{k,m}_{\ell,{\rm out}} := - \rho^{-3} \int_{\Omega \setminus B_\rho(x_c)} \eta \, \nabla \hat{u}^0_{k+1} \cdot \overline{\nabla \hat{u}^m_{\ell+k+1}} \, \di x.
\end{equation}
\begin{proposition} \label{prop:data}
    Let \( \Omega \subset \R^3 \) be a bounded Lipschitz domain, \( \eta \in L^2(\Omega) \), and let \( B_\rho(x_c) \) be any ball.
    Then, for \( k, \ell \in \N_0 \) and \( m \in \Z_\ell \), the data \eqref{eq:data_noisy} and \eqref{eq:data_in} satisfy
    \begin{equation} \label{eq:data_split}
        \tilde{d}^{k,m}_\ell = d^{k,m}_\ell + e^{k,m}_{\ell,{\rm noise}} + e^{k,m}_{\ell,{\rm out}}.
    \end{equation}
    The error term corresponding to the measurement noise satisfies
    \begin{equation} \label{eq:e_noise_bound}
        \abs{e^{k,m}_{\ell,{\rm noise}}} \leq \varepsilon \rho^{-3} C_{k+1} C_{\ell+k+1} M_{k+1} M_{\ell+k+1},
    \end{equation}
    and the error term corresponding to the violation of the support condition satisfies
    \begin{equation} \label{eq:e_out_bound}
        \abs{e^{k,m}_{\ell,{\rm out}}} \leq \rho^{-3} C_{k+1} C_{\ell+k+1} \, \kappa^{\ell+2k} \norm{\eta}_{L^1(\Omega \setminus B_\rho(x_c))}.
    \end{equation}
\end{proposition}
\begin{proof}
    The proof is given in Appendix~\ref{sec:proof_prop}.
\end{proof}

The noise term is weighted by the sizes of the two embedded current patterns.
By \eqref{eq:grad_u_hat} and \eqref{eq:C_n}, the product of gradients in \eqref{eq:e_out} is bounded by \( C_{k+1} C_{\ell+k+1} \abs{T^{-1} x}^{\ell+2k} \), which is at most \( C_{k+1} C_{\ell+k+1} \) in \( B_\rho(x_c) \) but grows outside the ball, where \eqref{eq:e_out} is considered.
The part of \( \eta \) outside the ball is therefore weighted by up to \( \kappa^{\ell+2k} \), and its effect grows with the order \( \ell + 2k \) of the coefficients, that is, the degree of \( \psi^{k,m}_\ell \).

The errors in the data are propagated by the recursion \eqref{eq:algo}, which is linear in the data.
Let \( \mathcal{A} \) denote the linear map that takes data to the Zernike coefficients by \eqref{eq:algo}. Then Proposition~\ref{prop:data} gives
\begin{equation} \label{eq:coef_split}
    \tilde{c} = c + \mathcal{A} (e_{\rm noise}) + \mathcal{A} (e_{\rm out}),
\end{equation}
where we have dropped the indices.
The error in the coefficients is thus obtained by running the algorithm on the corresponding error terms alone.
In particular, the propagation of noise can be studied without any measurements, by running the algorithm on simulated noise.
Note that Proposition~\ref{prop:data} bounds only the errors in the data; the map \( \mathcal{A} \) may amplify them further, independently of the ball, and this is studied numerically in Section~\ref{sec:num_noise}.

Proposition~\ref{prop:data} describes how the choice of the ball affects the errors in the data.
A ball encloses \( \Omega \) if and only if \( \kappa \leq 1 \).
Then the support condition holds for every perturbation, the term \eqref{eq:e_out} vanishes, and the weights satisfy \( M_n \leq \abs{\partial \Omega}^{1/2} \).
For a ball that does not enclose \( \Omega \), such as a zoom ball, \( \kappa > 1 \), and the weights in \eqref{eq:e_noise_bound} satisfy \( M_{k+1} M_{\ell+k+1} \leq \abs{\partial \Omega} \kappa^{\ell+2k} \), while \eqref{eq:e_out_bound} contains the factor \( \kappa^{\ell+2k} \) directly.
This factor alone does not indicate a loss of stability, since the data carry a similar geometric weight; for concentric balls, Remark~\ref{remark:concentric} shows that the data and the noise terms \eqref{eq:e_noise} are multiplied by the same factor, so their ratio does not depend on the radius.
A zoom ball should nevertheless contain the support of \( \eta \) with a safety margin, since any part of \( \eta \) outside the ball enters \eqref{eq:e_out} with weights up to \( \kappa^{\ell+2k} \).
In Section~\ref{sec:numerics}, the zoom ball is chosen heuristically so that its sphere stays close to \( \partial \Omega \).
\begin{remark} \label{remark:out}
    Although \( \norm{\eta}_{L^1(\Omega \setminus B_\rho(x_c))} \) in \eqref{eq:e_out_bound} is unknown in practice, the error term \eqref{eq:e_out} is an explicit integral of \( \eta \) against a known polynomial.
    Replacing \( \eta \) with a reconstruction in an enclosing ball approximates it by quadrature over \( \Omega \setminus B_\rho(x_c) \), which can be used to estimate how much each coefficient is polluted or to approximately remove the contribution of \( \eta \) outside a zoom ball from the data.
    The approximation is most reliable for low orders.
    The reconstruction in the enclosing ball is blurred, so it may be nonzero outside the zoom ball even when the support condition holds, and its errors there enter \eqref{eq:e_out} with weights up to \( \kappa^{\ell+2k} \).
\end{remark}

\section{Numerical example: a two-stage reconstruction} \label{sec:numerics}

This numerical example is intended as a proof of concept: we use the simplest possible implementation, with hard cut-offs of the expansion as the only regularization, and do not employ the regularization schemes developed for the two-dimensional method in~\cite{Autio2025}.
We test Theorem~\ref{thm:main} on a rubber duck built as a union of four ellipsoids forming the body, the head, the beak and the tail, see Figure~\ref{fig:ducks}.
The duck is not convex where the ellipsoids meet, but since the ellipsoids intersect transversely, its boundary is Lipschitz, which is all that the theorem requires.
We measure lengths in units in which the smallest ball enclosing the duck is the unit ball \( B \) centered at the origin.
The perturbation is a dome in the head of the duck, a hemispherical shell with the open side down,
\begin{equation} \label{eq:eta_duck}
    \eta(x) = \begin{cases} \tfrac{1}{10}, & a_i < \abs{x - x_b} \leq a \text{ and } x_3 \geq x_{b,3}, \\ 0, & \text{otherwise}, \end{cases} \quad x_b = (0.37, 0, 0.17)^{\top}, \enskip a = 0.252, \enskip a_i = 0.191.
\end{equation}
Its support is the upper half of the spherical shell between the radii \( a_i \) and \( a \) around \( x_b \), of thickness \( 0.061 \), and it lies inside the head at the distance \( 0.081 \) from the boundary of the duck.
The perturbation is discontinuous, but the theorem requires only that \( \eta \) is square-integrable.
The duck is symmetric with respect to the plane \( y = 0 \), and all slice plots are drawn on this plane.

Sections~\ref{sec:stage1} and~\ref{sec:stage2} use noiseless data; noise is studied in Sections~\ref{sec:num_noise} and~\ref{sec:num_noisy}, and a violated support condition in Section~\ref{sec:num_support}.
The reconstruction proceeds in two stages, both of which are instances of Theorem~\ref{thm:main}.
In the first stage we use the enclosing ball, which requires no prior information.
Its reconstruction is coarse, but it tells us where the perturbation is.
In the second stage we choose a zoom ball \( B_{\rho_2}(x_{c,2}) \) that contains the estimated support of \( \eta \). 
The zoom ball is placed in relation to the boundary of the duck by following the guidelines given in Section~\ref{sec:stability}. 

\subsection{The setup} \label{sec:num_flow}

Since linearized data cannot be measured directly, we instead simulate difference data, that is, the change of the boundary voltage caused by the perturbation,
\begin{equation} \label{eq:difference_data}
    (\Lambda_\Omega(1 + \eta) - \Lambda_\Omega(1)) \hat{p}_{k+1},
\end{equation}
and we use it in place of \( (F_\Omega \eta) \hat{p}_{k+1} \) in \eqref{eq:data}.
For a small perturbation the two differ only by a term of second order in \( \eta \), and this linearization error is included in all reconstructions below.

\begin{figure}[!htb]
    \centering
    \includegraphics[width=.8\textwidth]{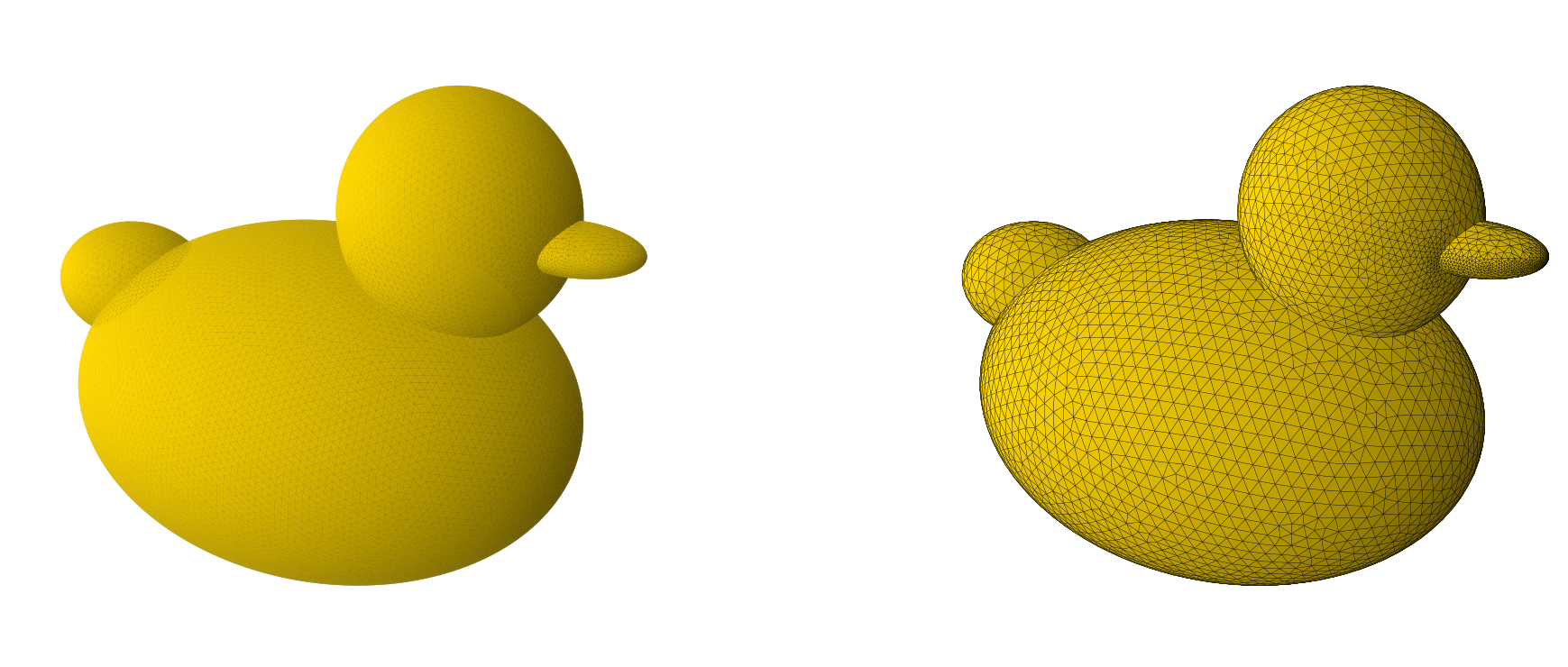}
    \caption{Left: the true duck \( \Omega \), where the measurements are simulated (curved quadratic tetrahedral mesh, mean boundary edge length \( 0.023 \)). Right: the model duck \( \Omega_h \) (linear tetrahedral mesh, mean boundary edge length \( 0.039 \)).}
    \label{fig:ducks}
\end{figure}

The measurements are simulated in the \emph{true duck} \( \Omega \), whereas the design of the currents and the reconstruction use only a \emph{model} \( \Omega_h \) of it, see Figure~\ref{fig:ducks}.
Both are meshed with \texttt{Gmsh}~\cite{gmsh} from the same exact geometry, but with different mesh sizes and element orders.

The currents are applied through the \( N = 4531 \) boundary nodes of the model \( \Omega_h \).
In each stage, the input current patterns \( \hat{p}_{k+1} \) are evaluated by \eqref{eq:hat_Y_explicit} on the flat boundary triangles of the model, using their exterior normals.
Each boundary node \( x_j \) is then assigned the current
\begin{equation} \label{eq:electrode_currents}
    I^k_j = \int_{\partial \Omega_h} \hat{p}_{k+1} \, \phi_j \, \di S, \qquad j = 1, \dots, N,
\end{equation}
where \( \phi_j \) is the piecewise linear hat function of \( x_j \) on \( \partial \Omega_h \).
Since the hat functions sum to one, the node currents add up to the total current of \( \hat{p}_{k+1} \), which is zero by \eqref{eq:hat_Y_mean}.
The first pattern \( \hat{p}_1 \) does not depend on the ball, since \( \nabla u^0_1 \) is constant, so its measurement is shared by the two stages.
Hence each stage uses the five currents \( \hat{p}_1, \dots, \hat{p}_5 \), and the two-stage experiment requires only nine current injections in total.

\begin{figure}[!htb]
    \centering
    \subfloat[Stage~1, \( k = 0 \)]{\includegraphics[width=.32\textwidth]{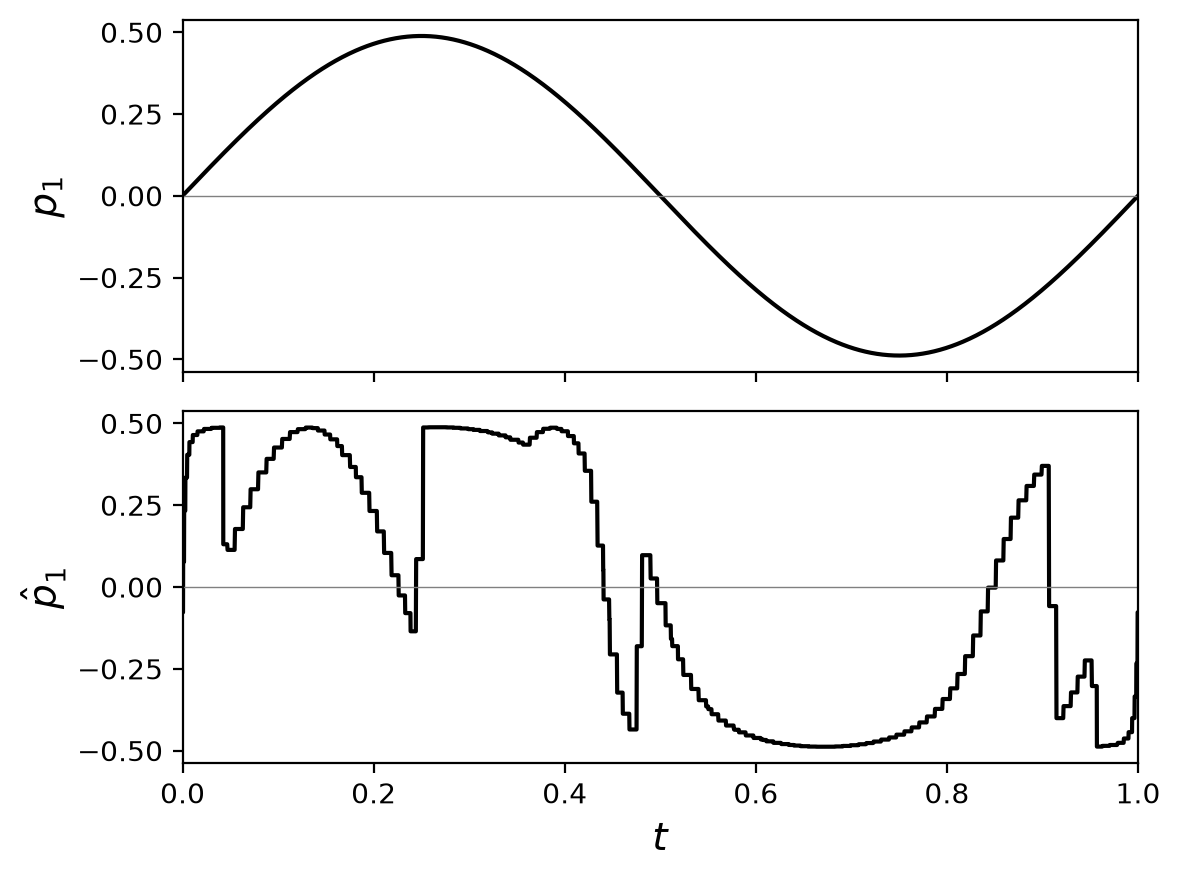}}
    \hfill
    \subfloat[Stage~1, \( k = 2 \)]{\includegraphics[width=.32\textwidth]{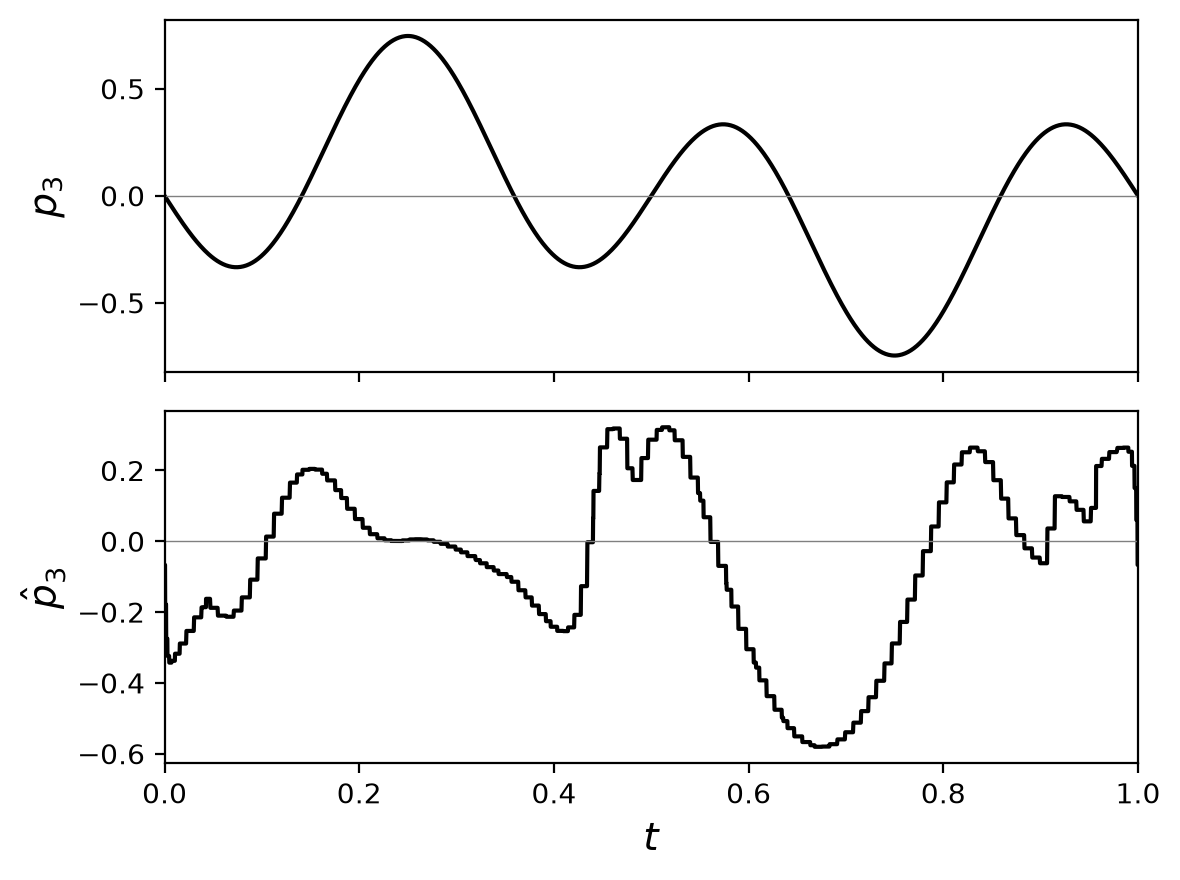}}
    \hfill
    \subfloat[Stage~2, \( k = 2 \)]{\includegraphics[width=.32\textwidth]{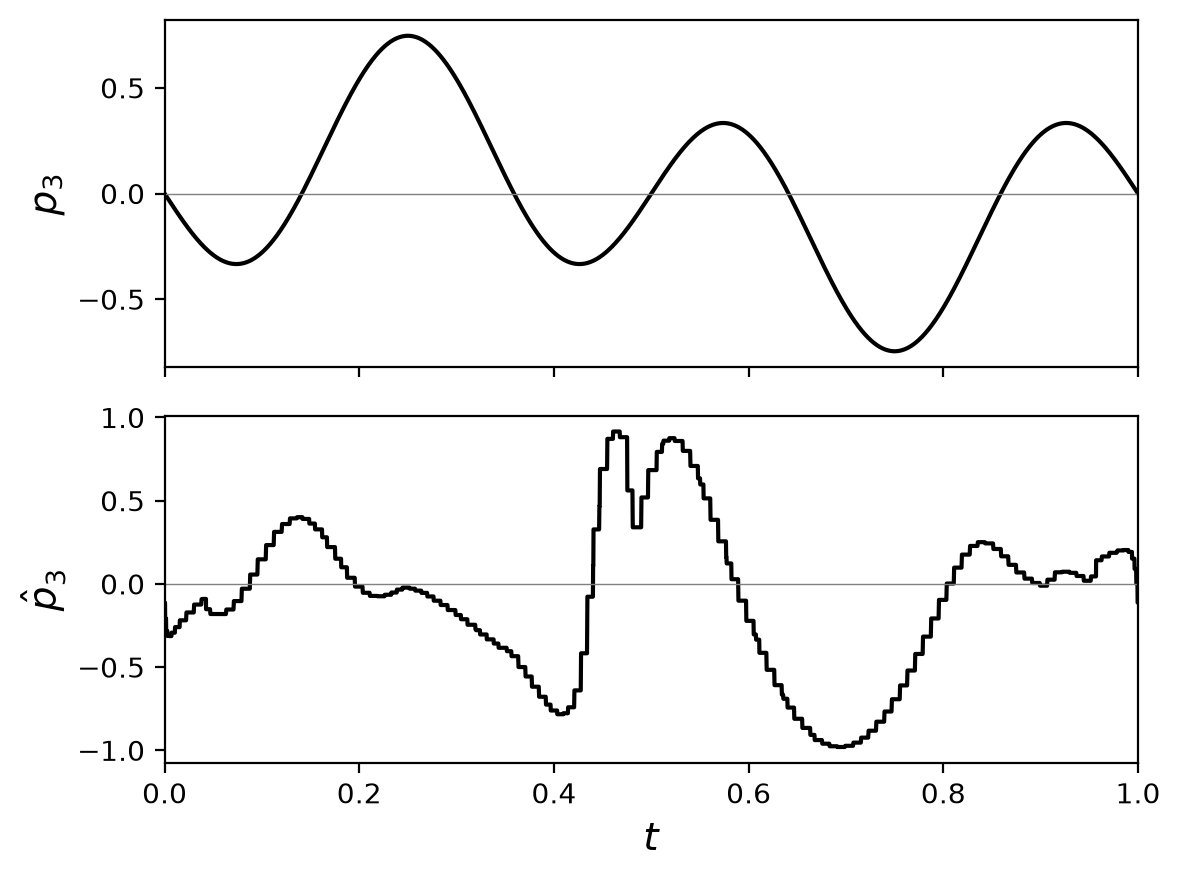}}
    \caption{Currents along the outline of the duck in the plane \( y = 0 \), against the normalized arclength \( t \in [0, 1) \) counterclockwise from the tip of the beak (the tail is at \( t \approx 0.5 \)). Top: \( p_{k+1} \) on the unit circle, with \( t \) the angle divided by \( 2\pi \). Bottom: the applied \( \hat{p}_{k+1} \) on the model duck, shown as the mean current density.}
    \label{fig:currents}
\end{figure}

Figure~\ref{fig:currents} compares two of the Stage~1 patterns with their counterparts on the sphere.
The embedded patterns are weaker where the duck lies deep inside the ball, as described by \eqref{eq:hat_Y_explicit}.
The Stage~2 pattern in Figure~\ref{fig:currents}(c) shows the opposite effect.
The zoom ball of Section~\ref{sec:stage1} contains the head and the front of the body, and again by \eqref{eq:hat_Y_explicit} the pattern is largest on the tail, which is outside the ball and farthest from its center.

On the measurement side, each node current is spread uniformly over the part of the true boundary that is closer to that node than to any other node, which gives a current density \( f_k \) on \( \partial \Omega \).
The potentials are computed with quadratic finite elements on the curved mesh of the true duck, with \( 4.8 \cdot 10^5 \) degrees of freedom, using \texttt{scikit-fem}~\cite{skfem}.
To avoid cancellation, the difference \( w_k = u^{1+\eta}_{f_k} - u^1_{f_k} \) is solved directly from
\begin{equation}
    \int_\Omega (1 + \eta) \nabla w_k \cdot \nabla v \, \di x = - \int_\Omega \eta \, \nabla u^1_{f_k} \cdot \nabla v \, \di x, \qquad v \in H^1(\Omega),
\end{equation}
which follows by subtracting the weak forms of the two problems.
The voltage change is recorded at the boundary nodes \( x_j \) of the model, which lie on the smooth surface of the true duck.

In the reconstruction, the measured voltage change is interpolated linearly on the boundary of the model and shifted to zero mean, which gives an approximation of \eqref{eq:difference_data}.
The data \eqref{eq:data} are then computed as integrals over \( \partial \Omega_h \).
Since \( \eta \) is real-valued, we use the symmetry
\begin{equation}
    c^{k,-m}_\ell = (-1)^m \overline{c^{k,m}_\ell}
\end{equation}
on the reconstructed coefficients by averaging.
For comparison, the true coefficients of \( \eta_T \) are computed by quadrature on the true duck.

As in \cite{Garde2025}, we visualize truncated expansions.
For the true coefficients \( c^{k,m}_\ell \) and the reconstructed ones \( \tilde{c}^{k,m}_\ell \) we plot
\begin{equation} \label{eq:omega_duck}
    \omega_K = \sum_{k=0}^{K} \sum_{\ell=0}^{\ell_k} \sum^\ell_{m = -\ell} \mathrm{Re} \big( c_{\ell}^{k,m} \, \psi_{\ell}^{k,m} \circ T^{-1} \big), \quad
    \widetilde{\omega}_K = \sum_{k=0}^{K} \sum_{\ell=0}^{\ell_k} \sum^\ell_{m =-\ell} \mathrm{Re} \big( \tilde{c}_{\ell}^{k,m} \, \psi_{\ell}^{k,m} \circ T^{-1} \big)
\end{equation}
inside the reconstruction ball.
Here \( K + 1 \) is the number of measurements used, and the cut-offs \( \ell_k \) of the angular degree act as a regularization.
The triangular structure of \eqref{eq:algo} ensures that the cut-offs do not affect the computed coefficients; they only select which are used.

\subsection{Stage 1: localization with the enclosing ball} \label{sec:stage1}

\begin{figure}[!htb]
    \centering
    \includegraphics[width=\textwidth]{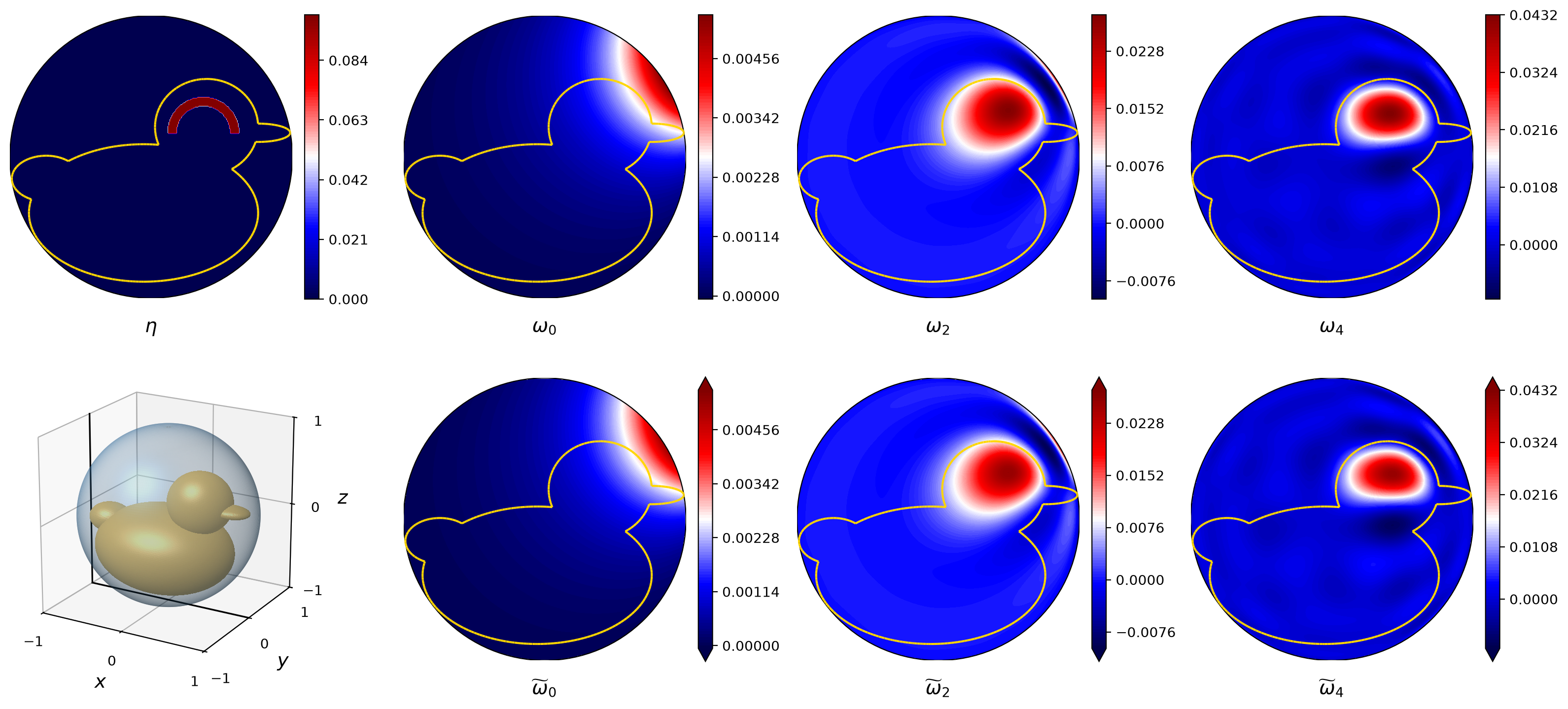}
    \caption{Stage~1, enclosing ball \( B \). Top: \( \eta \) from \eqref{eq:eta_duck} and \( \omega_K \) for \( K = 0, 2, 4 \). Bottom: the duck in the enclosing ball, with the plane \( y = 0 \) marked by black lines on the walls, and \( \widetilde{\omega}_K \) from noiseless difference data. The reconstructions use the color scales of the top row.}
    \label{fig:noiseless}
\end{figure}

Figure~\ref{fig:noiseless} shows the true and the reconstructed expansions in the enclosing ball for noiseless data, where the cut-offs are \( \ell_k \in \{ 20, 18, 14, 8, 4 \} \) for \( k \in \{ 0, \dots, 4 \} \).
These cut-offs, as well as those of Section~\ref{sec:stage2}, are chosen by visual inspection of the noiseless reconstructions; a data-driven choice is given in Section~\ref{sec:num_noisy}.
The reconstructions follow the true expansions closely, and \( K = 2 \) already locates the perturbation in the head of the duck.

For \( k \leq 2 \), the reconstructed coefficients are uniformly about \( 5\,\% \) too small.
We attribute this common amplitude factor to the nonlinearity of the problem.
Here and below, the error at level \( k \) is the relative error \( \norm{\tilde{c}_k - c_k} / \norm{c_k} \), where \( c_k \) is the vector of the coefficients \( c^{k,m}_\ell \) of \( \eta_T \) with \( \ell \leq \ell_k \) and \( m \in \Z_\ell \), \( \tilde{c}_k \) is the corresponding vector of reconstructed coefficients, and \( \norm{\cdot} \) is the Euclidean norm of these vectors.
The remaining, much smaller error comes from modeling errors: the model is faceted, so its normals differ from those of the true duck, most at the creases; the applied current is constant on each patch instead of smooth; and the voltages are known only at the nodes.
The recursion propagates these errors to the higher levels and angular degrees, which is why the cut-offs \( \ell_k \) decrease with \( k \).
The level \( k = 4 \) does not add much additional information to the reconstructions, with an error of \( 47\,\% \).
Since the perturbation occupies only a small part of the enclosing ball, it needs rapidly oscillating basis functions of high angular degree; Stage~2 addresses this by changing the ball rather than increasing the cut-offs.

For Stage~2 we only need to know roughly where the perturbation is, which the low-order reconstruction \( \widetilde{\omega}_2 \) provides.
We take the region of the model where \( \abs{\widetilde{\omega}_2} \) is at least half of its maximum and enclose it in the smallest possible ball.
Since a truncated reconstruction is a blurred version of \( \eta \), and by Proposition~\ref{prop:data} the zoom ball must not cut off part of the support, we enlarge the radius of this ball by \( 50\,\% \) and call the result the support estimate.
Following Section~\ref{sec:stability}, we then choose the zoom ball as the ball that contains the support estimate and minimizes the largest distance from a point of \( \partial \Omega_h \) to its sphere, which keeps the factor \( \abs{T^{-1} x} \) in the weights \eqref{eq:M} close to one.
The support estimate contains the support of \( \eta \) with a small margin, and the zoom ball has the center \( x_{c,2} = (0.277, 0, -0.006)^{\top} \) and the radius \( \rho_2 = 0.756 \), see Figure~\ref{fig:zoom}; for it, \eqref{eq:kappa} gives \( \kappa = 1.68 \), attained at the tip of the tail.

\subsection{Stage 2: reconstruction in the zoom ball} \label{sec:stage2}

Since \( x_{c,2} \neq 0 \), the patterns of the zoom ball are not multiples of those of the enclosing ball, cf.~Remark~\ref{remark:concentric}.
With the zoom ball fixed, its zonal patterns are applied as new currents through \eqref{eq:electrode_currents}, and the experiment is repeated as in Stage~1.

\begin{figure}[!htp]
    \centering
    \includegraphics[width=\textwidth]{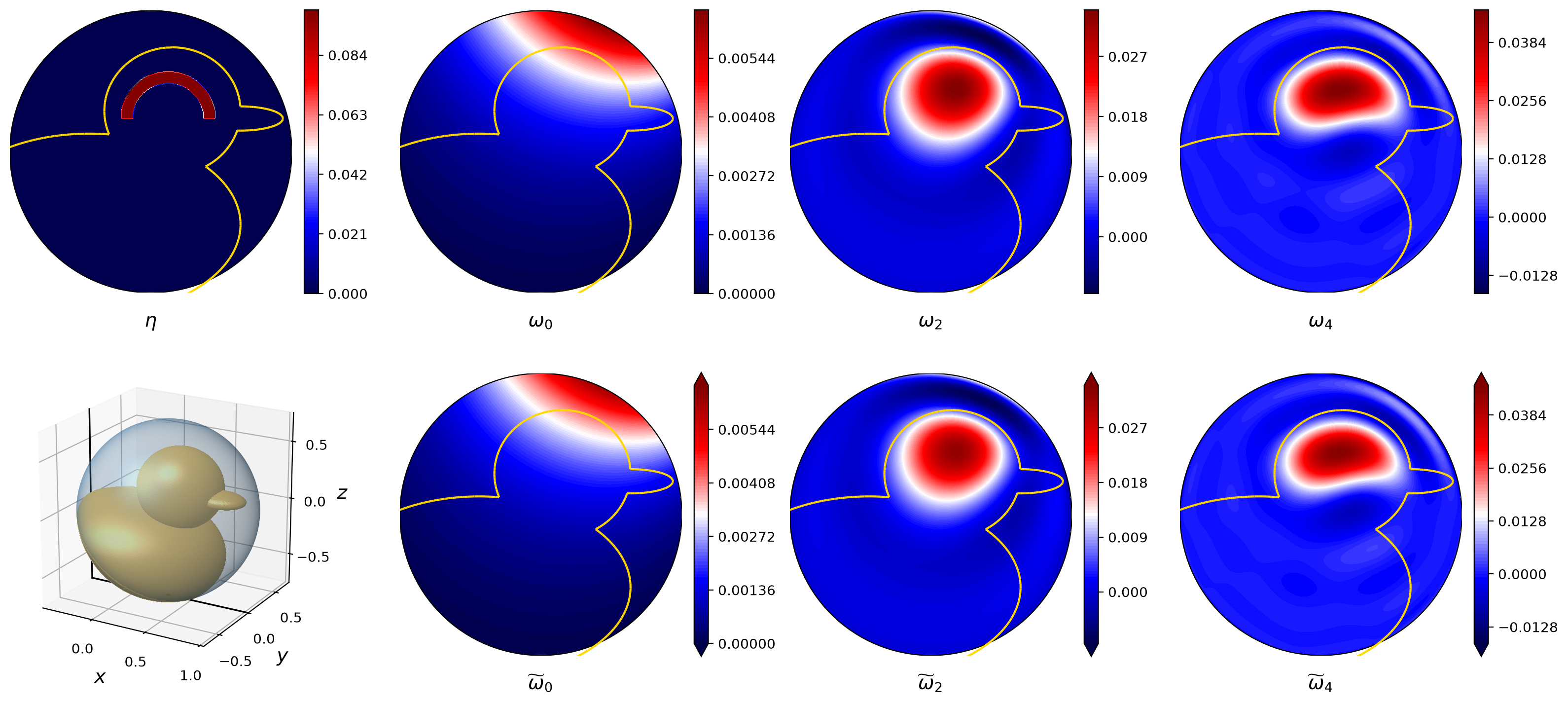}
    \caption{As Figure~\ref{fig:noiseless}, but for Stage~2 in the zoom ball \( B_{\rho_2}(x_{c,2}) \); the bottom-left panel shows the duck cut at the zoom ball.}
    \label{fig:zoom}
\end{figure}

In the zoom ball, the perturbation fills a larger part of the reconstruction ball than in \( B \), and fewer angular degrees are needed.
Figure~\ref{fig:zoom} shows the reconstructions for \( K = 0, 2, 4 \) with the cut-offs \( \ell_k \in \{ 10, 10, 8, 6, 4 \} \) for \( k \in \{0, \dots, 4\} \).
The error of the coefficients is again mostly the common amplitude factor of Stage~1, and the level \( k = 4 \) is now reconstructed reliably, with an error of \( 8\,\% \).
For a given \( k \), however, the error grows with \( \ell \) faster than in Stage~1, as Proposition~\ref{prop:data} predicts, see Section~\ref{sec:num_noise}.

Comparing Figures~\ref{fig:noiseless} and~\ref{fig:zoom} shows what the change of the ball achieves.
Both reconstructions \( \widetilde{\omega}_4 \) locate the dome, and in both the exact expansion \( \omega_4 \) is a blurred version of it; the cavity of the dome is below the resolution of either ball.
In the enclosing ball, \( \widetilde{\omega}_4 \) is a rounded blob whose maximum is shifted towards the beak.
In the zoom ball, the maximum lies on the axis of the dome, and the reconstruction bends along the dome.
To the eye, the reconstructions are indistinguishable from the exact expansions \( \omega_K \) in both stages, since their error is mainly the common amplitude factor.
The resolution is thus limited by the truncation of the expansion rather than by the reconstruction, and the improvement comes from the basis.

\subsection{Noise propagation and the choice of the ball} \label{sec:num_noise}

We now add noise to the measurements.
In both balls, each input current is normalized to unit norm in \( L^2(\partial \Omega_h) \), and the measured voltage change of the normalized current receives independent Gaussian noise at every node and in every measurement.
The data \eqref{eq:data} are recovered by multiplying with \( \norm{\hat{p}_{k+1}}_{L^2(\partial \Omega_h)} \), so the noise in the data scales with the norm of the input current of the ball, as in \eqref{eq:e_noise}.
The noise has the same standard deviation in both balls, \( \sigma = \delta \max_k \norm{v_k}_{L^2(\partial \Omega_h)} / \abs{\partial \Omega_h}^{1/2} \), where \( v_k \) is the voltage change of the normalized Stage~1 current \( \hat{p}_{k+1} \).

\begin{figure}[!htb]
    \centering
    \includegraphics[width=.9\textwidth]{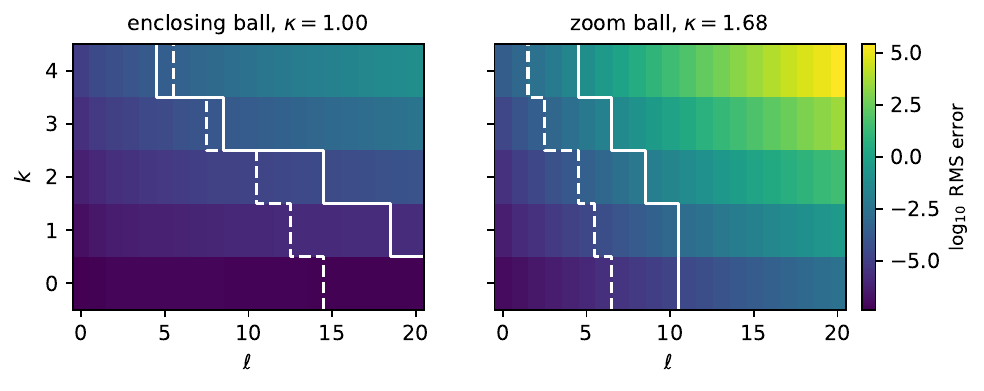}
    \caption{Root mean square of the propagated noise \( \mathcal{A}(e_{\rm noise}) \) on a common logarithmic color scale. Solid lines: the cut-offs \( \ell_k \) of Sections~\ref{sec:stage1} and~\ref{sec:stage2}. Dashed lines: the indicator of Section~\ref{sec:num_noise}, to the right of which the propagated noise exceeds the noiseless reconstructed coefficients.}
    \label{fig:noise_propagation}
\end{figure}

By \eqref{eq:coef_split}, the error caused by noise is \( \mathcal{A}(e_{\rm noise}) \), the recursion \eqref{eq:algo} applied to the noise terms \eqref{eq:e_noise} alone.
We compute these terms with the same quadrature as the data, for \( 30 \) realizations of the noise with \( \delta = 10^{-3} \), and with the same realizations in both balls.
This level is of the size of the linearization and modeling errors of Section~\ref{sec:stage1} as they appear in the coefficients: for each \( k \), the median over \( \ell \leq \ell_k \) of the ratio between the root mean square error of the noiseless reconstructed coefficients and that of the propagated noise at \( \delta = 1 \) lies between \( 0.5 \cdot 10^{-3} \) and \( 2.2 \cdot 10^{-3} \) in the enclosing ball.
In the voltages themselves, the linearization error is about \( 4 \)--\( 5\,\% \) of the voltage change, but it is smooth and shaped like the signal, so its effect on the coefficients is mainly the common amplitude factor.
Figure~\ref{fig:noise_propagation} shows the root mean square of \( \mathcal{A}(e_{\rm noise}) \) over \( m \) and the realizations for every \( k \) and \( \ell \).

The figure follows Proposition~\ref{prop:data}.
In the enclosing ball, \( \kappa = 1 \), and the error of the level \( k = 0 \) does not grow with \( \ell \).
In the zoom ball, it grows by the factor \( 1.66 \) per degree, in agreement with \( \kappa = 1.68 \) and the weight \( M_{\ell+k+1} \) in \eqref{eq:e_noise_bound}.
For \( k \geq 1 \), the recursion adds a growth of its own, and the error in the zoom ball still grows faster by about the factor \( \kappa \) per degree, so that it is larger by two orders of magnitude already at moderate degrees.
Since the coefficients of \( \eta_T \) also differ between the two balls, the relevant comparison is with the coefficients themselves, as follows.

The noise therefore limits the useful degrees, and much more so in the zoom ball.
As an indicator, we take for each \( k \) the smallest \( \ell \) at which the propagated noise exceeds the noiseless reconstructed coefficients, where we use the level \( \sqrt{2} \, \delta \) to account also for the linearization and modeling errors.
In the enclosing ball, the indicator is close to the cut-offs of Section~\ref{sec:stage1} for \( k \geq 3 \) but lies four to seven degrees below them for \( k \leq 2 \), whereas in the zoom ball it lies four to five degrees below the cut-offs of Section~\ref{sec:stage2} for every \( k \), see Figure~\ref{fig:noise_propagation}.
The gain in resolution of the zoom ball is thus paid for with stability, and its cut-offs have to be chosen according to the noise level.

\subsection{A noisy two-stage reconstruction} \label{sec:num_noisy}

We finally repeat both stages with noisy data, with \( \delta = 10^{-3} \) and without prior information on \( \eta \).
The indicator of Section~\ref{sec:num_noise} uses the noiseless reconstructed coefficients, which are unknown in practice.
Instead, we use the propagated noise at the level \( \sqrt{2} \, \delta \), which is computed from the noise model alone as in Section~\ref{sec:num_noise}.
For each \( k \), the cut-off \( \ell_k \) is chosen as the largest \( \ell \leq 20 \) at which the root mean square over \( m \) of the noisy reconstructed coefficients is at least twice that of this propagated noise.
In both stages, this criterion holds for every \( \ell \leq \ell_k \).
In Stage~1, this gives \( \ell_k \in \{ 13, 11, 9, 6, 3 \} \).
The zoom ball is then fitted to the noisy Stage~1 reconstruction as in Section~\ref{sec:stage1}, and it is close to the noiseless one, with \( \kappa = 1.68 \).
Its patterns are applied as new currents, and the measurements are simulated and perturbed by noise as before.
In Stage~2, the same rule gives \( \ell_k \in \{ 5, 4, 3, 2, 0 \} \), much lower than in Stage~1, as Section~\ref{sec:num_noise} predicts.
\begin{figure}[!htb]
    \centering
    \includegraphics[width=\textwidth]{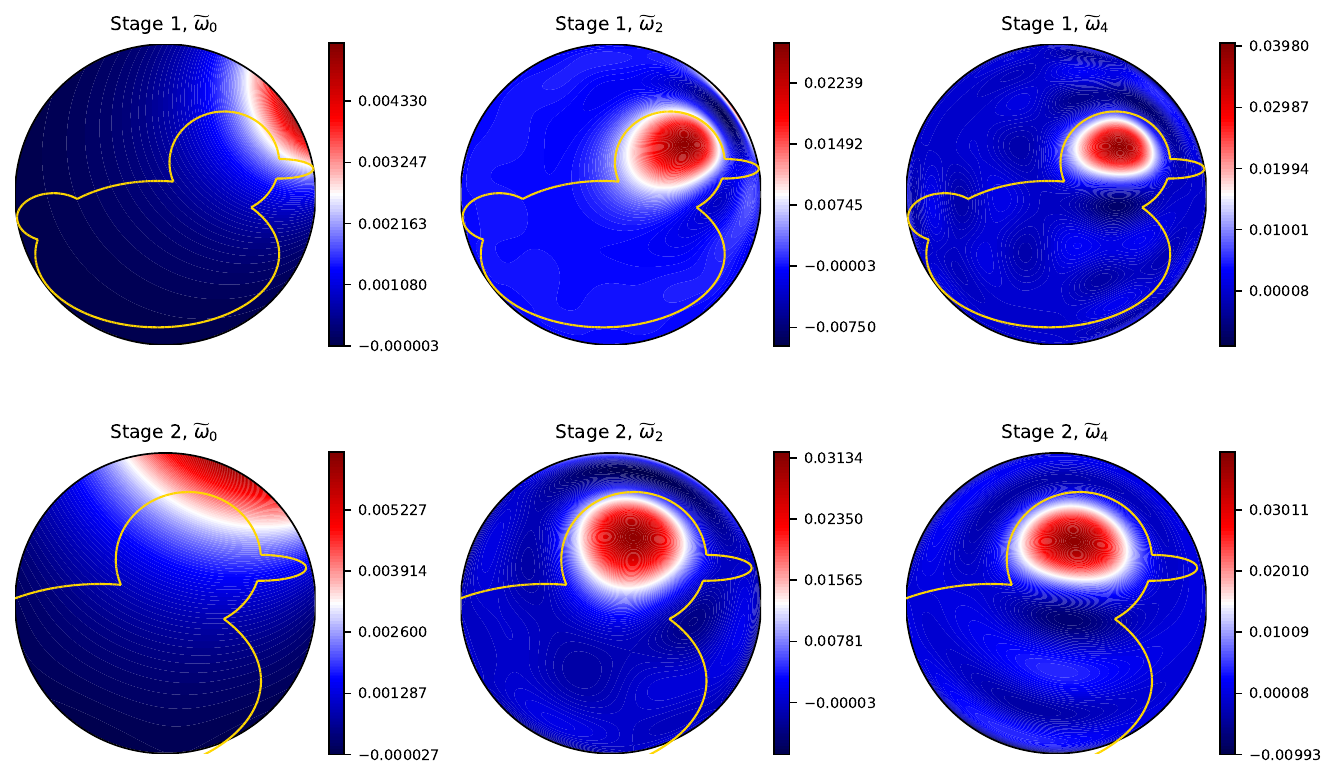}
    \caption{Noisy two-stage reconstruction, with the cut-offs chosen from the data. Top: \( \widetilde{\omega}_K \) of Stage~1 in the enclosing ball. Bottom: \( \widetilde{\omega}_K \) of Stage~2 in the zoom ball fitted to the noisy Stage~1 reconstruction. Each panel uses the color scale of the true \( \omega_K \) with the same cut-offs.}
    \label{fig:noisy}
\end{figure}

Figure~\ref{fig:noisy} shows the result.
With these cut-offs, the errors of the coefficients with \( k \leq 2 \) remain at the level of the common amplitude factor in both stages, so the added noise is controlled by the choice of the cut-offs.
Both reconstructions \( \widetilde{\omega}_4 \) locate the dome.
As in the noiseless case, Stage~2 places the maximum on the axis of the dome, whereas Stage~1 shifts it towards the beak.
With noise, however, the zoom ball allows only low degrees, and its reconstruction is not sharper than that of Stage~1; the second stage then improves the position of the perturbation rather than its resolution.
This limitation comes from the hard cut-offs, which discard all coefficients beyond the degree where the propagated noise dominates.

\subsection{Violating the support condition} \label{sec:num_support}

\begin{figure}[!htb]
    \centering
    \includegraphics[width=.85\textwidth]{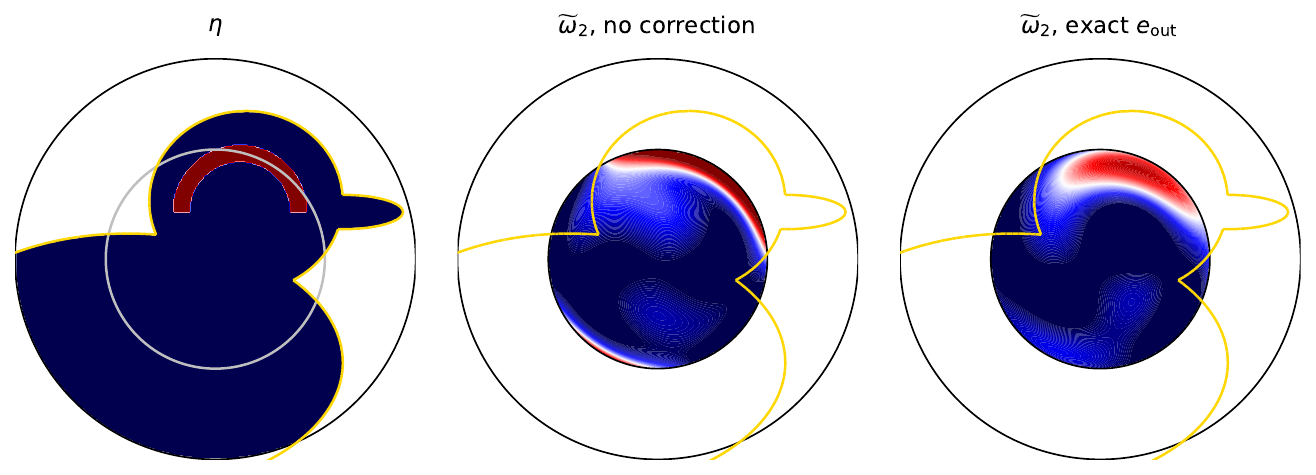}
    \caption{The plane \( y = 0 \) in the zoom ball (black circle). Left: \( \eta \) and the ball \( B_{0.413}(x_{c,2}) \) (gray circle). Middle and right: \( \widetilde{\omega}_2 \) in \( B_{0.413}(x_{c,2}) \) with \( \ell_k = 2 \), without correction and with the exact \( e_{\rm out} \) subtracted. Color scale \( [0, 0.06] \), the maximum of \( \omega_2 \) for the cut-off perturbation; values above \( 0.06 \) are shown in the darkest red, and negative values in the darkest blue.}
    \label{fig:support}
\end{figure}

To illustrate Proposition~\ref{prop:data} for a ball that violates the support condition, we keep the center of the zoom ball and reduce its radius to \( \rho = 0.413 \), so that \( 12.5\,\% \) of \( \norm{\eta}_{L^1(\Omega)} \) lies outside the ball; then \( \kappa = 3.1 \).
By Remark~\ref{remark:concentric}, the data of this ball are obtained from the noiseless Stage~2 measurements by rescaling, without new measurements.
Figure~\ref{fig:support} shows \( \eta \) and the ball, and the reconstruction without correction and with the exact \( e_{\rm out} \) in \eqref{eq:e_out} subtracted from the data.

Without correction, the reconstruction is shifted, and it has artifacts at the sphere; the relative errors of the coefficients with \( \ell \leq 2 \) are \( 19 \), \( 88 \) and \( 297\,\% \) for \( k = 0, 1, 2 \).
With the exact correction, the error for \( k = 0 \) drops to \( 6.4\,\% \), the level of the linearization error, which illustrates the splitting \eqref{eq:data_split}, and the reconstruction moves towards a blurred version of the cut-off perturbation.
For \( k = 1 \) and \( k = 2 \), however, the errors remain \( 16 \) and \( 101\,\% \), since the remaining errors are amplified by up to \( \kappa^{\ell+2k} \) with \( \kappa = 3.1 \).
A violation of the support condition can thus be corrected in principle at the lowest orders, but the safety margin of Section~\ref{sec:stage1} remains essential.

\section{Conclusion and future work} \label{sec:conclusions}

We have extended the direct Zernike reconstruction method for the three-dimensional linearized Calder\'on problem from the unit ball to bounded Lipschitz domains; the geometry enters only through the embedded current patterns.
Since the reconstruction ball need only contain the support of the perturbation, the reconstruction region is decoupled from the measurement geometry.
In the numerical example, which serves as a proof of concept, nine applied current patterns suffice for both stages combined.
The noiseless reconstructions are visually indistinguishable from the truncated Zernike expansions, so the resolution is limited by the truncation rather than by the reconstruction.
A zoom ball fitted to a first reconstruction improves the resolution in the noiseless case but is more sensitive to noise; with noise, it improves the position rather than the resolution.

Several directions remain open: the reconstruction ball could be chosen by optimizing \( \kappa \) and the weights \( M_n \) of Proposition~\ref{prop:data}, and the hard cut-offs could be replaced by a regularization, for instance by adapting the schemes of~\cite{Autio2025} to three dimensions.
The correction of Remark~\ref{remark:out} needs further study, as does the sensitivity of the embedded current patterns to an inaccurately modeled boundary.
Higher-order corrections to the linearization, see e.g.~\cite{Garde2022}, could reduce the common amplitude error caused by the nonlinearity.

Finally, the method assumes the continuum model, whereas in practice currents are applied through a finite number of electrodes~\cite{Somersalo1992}.
A natural approach is to average \( \hat{p}_{k+1} \) over each electrode and to replace the pairing in \eqref{eq:data} by a quadrature, cf.~\cite{Autio2025, Garde2021}.
We expect the resulting error to grow with the degree of the current patterns, so that the number of electrodes limits the recoverable levels.
For a zoom ball, the current patterns concentrate far from the center, which suggests placing electrodes accordingly; a study with the complete electrode model is left for future work.

\appendix

\section{Proofs} \label{sec:proofs}

\subsection{Proof of Theorem~\ref{thm:main}} \label{sec:proof}

We begin by proving the statement for \( \Omega = B \).
Let \( \tau \in L^2(B) \) and denote its unit ball data by
\begin{equation} \label{eq:data_ball}
    d^{k,m}_\ell(\tau; B) := \inner{(F_B \tau) \,p_{k+1},Y_{\ell+k+1}^m}_{L^2(\partial B)}.
\end{equation}
By \cite[Theorem~1.1]{Garde2025}, for \( \tau \in L^3(B) \) the Zernike coefficients \( c^{k,m}_\ell(\tau) \) of \( \tau \) are given by \eqref{eq:algo} with the constants \eqref{eq:Q} and with \( d^{k,m}_\ell(\tau; B) \) in place of \( d^{k,m}_\ell \).
Since \( Q^{k,m,k}_{\ell,0} \neq 0 \), this is equivalent to \eqref{eq:forward} with \( d^{k,m}_\ell(\tau; B) \) and \( c^{q,m}_{\ell+2s}(\tau) \) in place of \( d^{k,m}_\ell \) and \( c^{q,m}_{\ell+2s} \), respectively.
Both sides of this system are continuous linear functionals of \( \tau \in L^2(B) \): the right-hand side is a finite linear combination of the coefficients \( c^{q,m}_{\ell+2s}(\tau) = \inner{\tau, \psi^{q,m}_{\ell+2s}}_{L^2(B)} \), and by \eqref{eq:data_L2} the left-hand side is the integral of \( \tau \) against a polynomial, which is bounded on \( B \).
Since \( L^3(B) \) is dense in \( L^2(B) \), the system holds for every \( \tau \in L^2(B) \), and solving it by forward substitution gives \eqref{eq:algo}.
Hence, Theorem~\ref{thm:main} holds for \( \Omega = B \).

Next, we show that the data of \( \eta \in L^2(\Omega) \) measured on the boundary \( \partial \Omega \), which we denote as \( d^{k,m}_\ell \), coincide with \eqref{eq:data_ball} for \( \tau = \eta_T \).
Recall that \( \eta_0 \) is the zero-extension of \( \eta \) to \( \R^3 \), and the definition of \( \eta_T \) from \eqref{eq:eta_expand}.
We assume the support condition; the result then follows from a change of variables.
Let \( \ell_1, \ell_2 \in \N \), \( m_1 \in \Z_{\ell_1} \) and \( m_2 \in \Z_{\ell_2} \), and define \( g := \nabla u^{m_1}_{\ell_1} \cdot \overline{\nabla u^{m_2}_{\ell_2}} \).
Then,
\begin{align} \label{eq:embedding_identity}
    \inner{(F_\Omega \eta) \hat{Y}^{m_1}_{\ell_1}, \hat{Y}^{m_2}_{\ell_2}}_{L^2(\partial \Omega)} &= - \int_{\Omega} \eta \, (g \circ T^{-1}) \, \di x \nonumber \\
    &= - \int_{B_\rho(x_c)} \eta_0 \, (g \circ T^{-1}) \, \di x \nonumber \\
    &= - \rho^3 \int_{B} \eta_T \, g \, \di y \nonumber \\
    &= \rho^3 \inner{(F_B \eta_T) Y^{m_1}_{\ell_1}, Y^{m_2}_{\ell_2}}_{L^2(\partial B)}.
\end{align}
In the above, the first equality follows from \eqref{eq:data_L2} and \eqref{eq:grad_u_hat}.
The second equality uses the support condition.
The third equality is the change of variables \( x = T y \), and the last equality is \eqref{eq:data_L2} for the unit ball, where the embedded current patterns are the spherical harmonics.

Finally, choosing the indices \( (\ell_1, m_1) = (k+1, 0) \) and \( (\ell_2, m_2) = (\ell+k+1, m) \) in \eqref{eq:embedding_identity} gives \( d^{k,m}_\ell = d^{k,m}_\ell(\eta_T; B) \). 
By the unit ball case, \eqref{eq:algo} thus returns the Zernike coefficients of \( \eta_T \).
Moreover, \( \eta_0 = \eta_T \circ T^{-1} \) almost everywhere in \( B_\rho(x_c) \), and by the change of variables \( x = Ty \), \( \norm{\tau \circ T^{-1}}_{L^2(B_\rho(x_c))} = \rho^{3/2} \norm{\tau}_{L^2(B)} \) for \( \tau \in L^2(B) \), so the convergence of \eqref{eq:eta_expand} in \( L^2(B) \) carries over to \eqref{eq:eta_representation} in \( L^2(B_\rho(x_c)) \).
\hfill\qed

\subsection{Proof of Proposition~\ref{prop:data}} \label{sec:proof_prop}

We split the perturbation into its parts inside and outside the ball \( B_\rho(x_c) \) by \( \eta = \eta_{\rm in} + \eta_{\rm out} \), where \( \eta_{\rm in} := \eta \chi_{B_\rho(x_c)} \) and \( \eta_{\rm out} := \eta \chi_{\Omega \setminus B_\rho(x_c)} \).
The right-hand side of \eqref{eq:data_L2} is linear in \( \eta \), thus \( \tilde{d}^{k,m}_\ell \) decomposes as
\begin{align}
    \rho^3 \tilde{d}^{k,m}_\ell &= \inner{(F_\Omega \eta)\hat{p}_{k+1}, \hat{Y}^m_{\ell+k+1}}_{L^2(\partial \Omega)} + \inner{E\hat{p}_{k+1}, \hat{Y}^m_{\ell+k+1}}_{L^2(\partial \Omega)} \\ 
    &= \inner{(F_\Omega \eta_{\rm in})\hat{p}_{k+1}, \hat{Y}^m_{\ell+k+1}}_{L^2(\partial \Omega)} 
    + \inner{(F_\Omega \eta_{\rm out})\hat{p}_{k+1}, \hat{Y}^m_{\ell+k+1}}_{L^2(\partial \Omega)}
    + \inner{E\hat{p}_{k+1}, \hat{Y}^m_{\ell+k+1}}_{L^2(\partial \Omega)}.
\end{align}
In the above, the first term equals \( \rho^3 d^{k,m}_\ell \) by \eqref{eq:data_in}, and the last term equals \( \rho^3 e^{k,m}_{\ell,{\rm noise}} \) by \eqref{eq:e_noise}. 
It remains to identify the middle term.
Since \( \eta_{\rm out} \) vanishes in \( B_\rho(x_c) \), \eqref{eq:data_L2} gives
\begin{equation} \label{eq:e_out_again}
    \inner{(F_\Omega \eta_{\rm out}) \, \hat{p}_{k+1}, \hat{Y}^m_{\ell+k+1}}_{L^2(\partial \Omega)} = - \int_{\Omega \setminus B_\rho(x_c)} \eta \, \nabla \hat{u}^0_{k+1} \cdot \overline{\nabla \hat{u}^m_{\ell+k+1}} \, \di x = \rho^3 e^{k,m}_{\ell,{\rm out}},
\end{equation}
which proves \eqref{eq:data_split}.

Before proceeding with the error bounds \eqref{eq:e_noise_bound} and \eqref{eq:e_out_bound}, we first estimate the embedded current patterns.
By \eqref{eq:Y_hat} and \eqref{eq:grad_u_hat}, \( \hat{Y}^m_n(x) = \nu(x) \cdot \nabla u^m_n(T^{-1} x) \) for almost every \( x \in \partial \Omega \), and since \( \abs{\nu} = 1 \), \eqref{eq:C_n} gives
\begin{equation}
    \abs{\hat{Y}^m_n(x)} \leq C_n \abs{T^{-1} x}^{n-1}, \qquad x \in \partial \Omega.
\end{equation}
Squaring and integrating over \( \partial \Omega \) gives \( \norm{\hat{Y}^m_n}_{L^2(\partial \Omega)} \leq C_n M_n \).
We may use the Cauchy--Schwarz inequality with \( \norm{E}_{\mathscr{L}(L^2_\diamond(\partial \Omega))} \leq \varepsilon \) to estimate:
\begin{equation}
    \abs{e^{k,m}_{\ell,{\rm noise}}} 
    = \rho^{-3} \abs{\inner{E\hat{p}_{k+1}, \hat{Y}^m_{\ell+k+1}}_{L^2(\partial \Omega)}} 
    \leq \varepsilon \rho^{-3} \norm{\hat{p}_{k+1}}_{L^2(\partial \Omega)} \norm{\hat{Y}^m_{\ell+k+1}}_{L^2(\partial \Omega)}.
\end{equation}
Using \( \hat{p}_{k+1} = \hat{Y}^0_{k+1} \) and the bound \( \norm{\hat{Y}^m_n}_{L^2(\partial \Omega)} \leq C_n M_n \), we obtain \eqref{eq:e_noise_bound}.

Before proceeding with the bound \eqref{eq:e_out_bound}, we first show that \( \abs{T^{-1} x} \leq \kappa \) for all \( x \in \overline{\Omega} \).
The continuous function \( x \mapsto \abs{x - x_c} \) attains its maximum over the compact set \( \overline{\Omega} \) at some \( x^* \), and since \( \Omega \) is open and nonempty we have that \( x^* \neq x_c \).
If \( x^* \in \Omega \), then \( x^* + t(x^* - x_c) \in \Omega \) for some small \( t > 0 \), and this point is farther from \( x_c \) than \( x^* \), thus we must have \( x^* \in \partial \Omega \).
It then follows from \eqref{eq:kappa} that
\begin{equation} \label{eq:T-1_bound}
    \max_{x \in \overline{\Omega}} \abs{T^{-1} x} = \max_{x \in \overline{\Omega}} \frac{\abs{x-x_c}}{\rho} = \max_{x \in \partial \Omega} \frac{\abs{x-x_c}}{\rho} = \kappa.
\end{equation}
By \eqref{eq:grad_u_hat} and \eqref{eq:C_n}, the product of gradients satisfies
\begin{equation} \label{eq:grad_T-1_bound}
    \abs{(\nabla \hat{u}^0_{k+1} \cdot \overline{\nabla \hat{u}^m_{\ell+k+1}})(x)} = \abs{(\nabla u^0_{k+1} \cdot \overline{\nabla u^m_{\ell+k+1}})(T^{-1}x)} \leq C_{k+1} C_{\ell+k+1} \abs{T^{-1} x}^{\ell + 2k}.
\end{equation}
Finally, taking the absolute value in \eqref{eq:e_out_again} and using \eqref{eq:grad_T-1_bound} and \eqref{eq:T-1_bound} gives \eqref{eq:e_out_bound}.
\hfill\qed

\section*{Acknowledgments}

I wish to thank Nuutti Hyv\"onen (Aalto University) for early discussions and comments related to the subject of the paper.
This work was supported by Business Finland under the TomoHQ project (decision 758/31/2026).

\section*{Use of generative AI}

The large language model Claude Opus 5.5 (Anthropic) was used to revise the language and check the manuscript for errors, and the same model, through Claude Code, was used in implementing the numerical example of Section~\ref{sec:numerics}; the author has verified all content and takes full responsibility for it.

\section*{Data availability statement}

The code used to generate the numerical results of this article is openly available at GitHub: \url{https://github.com/mkhirv/duck-eit}. 
No other data were created or analyzed in this study.



\end{document}